\documentclass[11pt]{article}

\usepackage[T1]{fontenc}
\usepackage{lmodern}
\usepackage[margin=0.8in]{geometry}
\usepackage{mathtools,amssymb,amsthm}
\usepackage{tikz-cd}
\usepackage{xcolor}
\usepackage{parskip}
\usepackage{hyperref}
\usepackage{theoremref}
\theoremstyle{plain}
\newtheorem{theorem}{Theorem}
\newtheorem{proposition}[theorem]{Proposition}
\newtheorem{lemma}[theorem]{Lemma}
\newtheorem{corollary}[theorem]{Corollary}

\theoremstyle{definition}
\newtheorem{definition}[theorem]{Definition}
\newtheorem{example}[theorem]{Example}

\newcommand{\Mbar}{\overline{\mathcal M}}
\newcommand{\cC}{\mathcal C}
\newcommand{\cE}{\mathcal E}
\newcommand{\cL}{\mathcal L}
\newcommand{\LL}{\mathbb L}
\newcommand{\OO}{\mathcal O}
\newcommand{\QQ}{\mathbb Q}
\newcommand{\ev}{\mathsf{ev}}
\DeclareMathOperator{\Pic}{Pic}

\title{On positivity of $\psi$-classes on spaces of stable maps}
\author{Alessio Cela and Yi Qun Liu}
\date{}

\begin{document}

\maketitle

\begin{abstract}
Keel established the nefness of the psi-classes on the moduli
space of stable pointed curves in his paper ``Basepoint freeness
for nef and big line bundles in positive characteristic''. We show that nefness can
fail on moduli spaces of genus-zero stable maps to a product of
partial flag varieties. We quantify this failure by expressing
each psi-class as a linear combination of nef classes and
determining the negative coefficients explicitly. In particular, we characterise the tuples of line bundles
$L_1,\ldots,L_n$ on the target for which
$\mathbb L_i\otimes\bigotimes_{r=1}^n\operatorname{ev}_r^*L_r$
is nef.
\end{abstract}

\section*{Introduction}

The psi-classes are among the most natural tautological classes on the moduli space $\Mbar_{g,n}$ of stable pointed curves. The fibre of the cotangent line bundle $\LL_i$ at a pointed curve $(C,p_1,\ldots,p_n)$
is $T^*_{p_i}C$, and $\psi_i=c_1(\LL_i)$. The intersection theory of psi-classes on the moduli spaces
of stable pointed curves is a beautiful piece of mathematics,
governed in part by the string and dilaton equations
\cite[1.4.2 and 1.6.2]{Kock01}. These equations are encoded
in the first two Virasoro constraints, the full system of
which is equivalent to Witten's conjecture \cite{Witten91},
proved by Kontsevich \cite{Kontsevich92}.

Throughout this paper, we work over the complex numbers. The following theorem of Keel on the nefness of \(\psi\)-classes on the moduli space of stable pointed curves holds in arbitrary characteristic.

\begin{theorem}[{\cite[Proposition~4.7]{Keel99}}]
\label{thm:curves}
Let $g\geq 0$ and $n\geq 1$ satisfy $2g-2+n>0$. On the moduli stack
$\Mbar_{g,n}$ of stable pointed curves, the cotangent
line bundle
\[
    \LL_i=s_i^*\omega_\pi
\]
is nef for every $1\leq i\leq n$, where $\pi$ is the universal curve and
$s_i$ is its $i$-th section.
\end{theorem}
Our starting point is an alternative proof of
Theorem~\ref{thm:curves} over the smooth locus, presented by
Rahul Pandharipande in his lectures at the IH\'ES
\cite[pp.~9--11]{PandharipandeIHES}. As Pandharipande explained
to us, the argument was probably already well known to experts
in the 1990s, although it appears never to have been written
down. For a family of smooth pointed curves over a
smooth projective curve, the argument relies on the Hodge index
theorem applied to the associated smooth surface.
In \S\ref{sec:curves}, we briefly review this argument and
explain how to extend it to families of nodal curves.

As the next example shows, on moduli spaces of stable maps, nefness of psi classes fails.
\begin{example}
    Consider a degree-one map $f\colon C_1\cup_q C_2\to\mathbb P^1$, where $C_1\cong C_2\cong\mathbb P^1$. Suppose that $C_1$ is contracted and $C_2$ maps isomorphically to $\mathbb P^1$. Fix two markings $p_2$ and $p_3$ on $C_1$, and let $p_1$ move along $C_2$. The cotangent line bundle $\LL_1$ has degree $-1$ on this family. See Equation \eqref{eqn: self-int-diag-tilde}.
\end{example}

In this paper, we quantify this failure for genus-zero stable
maps to products of partial flag varieties by expressing each
psi-class as a linear combination of nef divisor classes,
with possibly negative coefficients.

Let $X$ be such a product over $\mathbb C$, with
Picard number $\rho$.
Let $H_1,\ldots,H_\rho$ be the pullbacks of the Pl\"ucker line bundles under the natural projections to Grassmannians, and let $\zeta_1,\ldots,\zeta_\rho$ be the Schubert curve classes satisfying $H_j\cdot\zeta_k=\delta_{jk}$. Write
\[
    \beta=\sum_{j=1}^{\rho}e_j\zeta_j,\qquad
    e_j\in\mathbb Z_{\geq 0},\qquad
    e=\sum_{j=1}^{\rho}e_j,\qquad J=\{j:e_j>0\}.
\]
We consider every $n\geq 1$ and every effective $\beta$, with
$n\geq 3$ if $\beta=0$.
On $\Mbar_{0,n}(X,\beta)$, write
\[
    \psi_i=c_1(\LL_i),\qquad
    L_r^j=\ev_r^*H_j,\qquad \ell_r^j=c_1(L_r^j),
\]
where $\ev_r$ denotes evaluation at the $r$-th marking.

In this paper, we study positivity properties of $\psi$-classes. To do so, we employ the basis of the rational Picard group of $\overline{\mathcal{M}}_{0,n}(X,\beta)$ constructed by Co\c{s}kun, Harris and Starr \cite{CIHS} for projective spaces and Co\c{s}kun and Starr \cite{CS} (see also Theorem \ref{thm:flags-picard} below). These works build on Pandharipande's study of the intersection theory of moduli spaces of genus-zero stable maps to projective
spaces \cite{Pan99} and Oprea's description of the rational
Picard group of moduli spaces of genus-zero stable maps to
flag varieties \cite{Oprea05}.

For a codimension-two class
$\gamma$ on $X$, write $H_\gamma=(\pi_{n+1})_*\ev_{n+1}^*\gamma$
for the incidence class, where $\pi_{n+1}$ forgets the last
marking. For $e_j\geq 2$, let $T_j$ be the class of the closure of the locus of maps $f\colon C\to X$ with smooth domain for which
$\phi_j\circ f$ is tangent to a fixed general hyperplane section
of $G_j$ in its Pl\"ucker embedding. See \S\ref{sec:divisors}.  For $n+e\geq 4$ and $\beta\ne 0$, consider the homomorphism
\begin{equation}\label{eqn: map-v}
    v\colon
    \Pic_{\QQ}\!\left(
        \overline M_{0,n+e}/
        (\mathfrak S_{e_1}\times\cdots\times\mathfrak S_{e_\rho})
    \right)
    \longrightarrow
    \Pic_{\QQ}\bigl(\Mbar_{0,n}(X,\beta)\bigr)
\end{equation}
defined as follows. For each $j\in J$, choose one general hyperplane in the
Pl\"ucker embedding of $G_j$ and let $D_j$ be its pullback to $X$.
For a general stable map $f\colon C\to X$, mark the $e_j$ points
of $f^{-1}D_j$, forget the map and stabilise the pointed curve.
The group $\mathfrak S_{e_j}$ permutes the new markings in the
$j$-th block.

\begin{theorem}\label{thm:flags}
For every $1\leq i\leq n$, the following identities hold in
$\Pic_{\QQ}\bigl(\Mbar_{0,n}(X,\beta)\bigr)$.
\begin{enumerate}
\item[(i)] If $\beta=0$ and $n\geq 3$, then
$\Mbar_{0,n}(X,0)=X\times\overline M_{0,n}$ and
$\psi_i=\operatorname{pr}_2^*\psi_i$,
where $\psi_i$ is the $i$-th psi-class on
$\overline M_{0,n}$. 

\item[(ii)] If $\beta\ne 0$ and $n+e\geq 4$, then
\[
    \psi_i=v(\psi_i)-\sum_{j\in J}\ell_i^j.
\]

\item[(iii)] If $\beta\ne 0$ and $n+e\leq 3$, then
\[
\renewcommand{\arraystretch}{1.2}
\begin{array}{ccl}
 (n,e) & \beta & \psi_i \\ \hline
 (2,1) & \zeta_j & \ell_{3-i}^j-\ell_i^j \\
 (1,2) & 2\zeta_j & \tfrac12 T_j-\ell_1^j \\
 (1,2) & \zeta_j+\zeta_k\ (j\ne k) &
             H_{h_jh_k}-\ell_1^j-\ell_1^k \\
 (1,1) & \zeta_j & H_{h_j^2}-2\ell_1^j .
\end{array}
\]
\end{enumerate}
\end{theorem}
Note that we use \(\psi_i\) to denote the psi-class on both the moduli stack of stable maps and the moduli stack of stable curves. It will always be clear from the context which stack is intended.

When $e_j>0$ for all $j$ and $n+e\geq 4$, Co\c{s}kun and Starr
\cite[Theorem~5.1]{CS} describe the nef cone of $\Mbar_{0,n}(X,\beta)$ as the direct sum of the image under $v$ of the nef cone of the quotient in \eqref{eqn: map-v} and the cone generated by the evaluation classes $L_r^j$ together with the incidence and tangency
classes. In particular, $v$ preserves nefness\footnote{
The proof of \cite[Lemma~3.4]{CIHS} uses the characteristic-zero
assumption to ensure that, for every stable map, the inverse
image of a general hyperplane is reduced. This may fail in
positive characteristic.
}. By Theorem~\ref{thm:curves} and the finiteness of the quotient map,
$\psi_i$ is nef, and hence so is $v(\psi_i)$. Each $L_i^j$ is also
nef.

We obtain the following
sharp criterion.

\begin{corollary}\label{cor:flags-nef}
Fix $1\leq i\leq n$ and integers $a_1,\ldots,a_\rho$.
The line bundle
\[
    \LL_i\otimes\bigotimes_{r=1}^{\rho}(L_i^r)^{\otimes a_r}
\]
is nef on $\Mbar_{0,n}(X,\beta)$ if and only if the corresponding
conditions below hold.
\begin{enumerate}
\item[(i)] If $n+e\geq 3$, then $a_r\geq 1$ whenever $e_r>0$
and $a_r\geq 0$ whenever $e_r=0$.

\item[(ii)]If $n=e=1$, write $\beta=\zeta_j$ and let
$\phi_j\colon X\to G_j=\operatorname{Gr}(d,V)$ be the
corresponding projection. Then
\begin{itemize}
    \item $a_j\geq 2$;
    \item $a_r\geq -1$ if $\phi_r$ and $\phi_j$ arise from the same flag variety factor of $X$ and $\phi_r$ parametrises subspaces of dimension $d-1$ or $d+1$.
    \item $a_r\geq 0$ for all remaining indices.
\end{itemize}
\end{enumerate}
\end{corollary}

In particular, for every nonzero effective class $\beta$,
none of the cotangent line bundles on $\Mbar_{0,n}(X,\beta)$
is nef. We construct the test curves in \S\ref{sec:flags}
and prove Theorem~\ref{thm:flags}(i)--(ii) in
\S\ref{sec:flags-proof}. In \S\ref{sec:small-cases} we prove
part~(iii) and Corollary~\ref{cor:flags-nef}.

It is natural to ask whether analogous positivity results
hold in higher genus. Two particularly interesting cases
are provided by the desingularisations of the main component of the moduli space of stable maps to projective space
constructed by Vakil and Zinger \cite{VZ08} in genus one
and by Battistella and Carocci \cite{BC23} in genus two.

\subsection*{Acknowledgements}

This paper grew out of a project undertaken by Yi Qun Liu under
the supervision of Alessio Cela as part of the Summer Research
in Maths (SRIM) programme at the University of Cambridge.
We thank the Faculty of Mathematics for organising the programme and all those who generously contributed to its funding.

We are grateful to Rahul Pandharipande for his insightful lecture at the IH\'ES and to Dhruv Ranganathan for helpful discussions.

Alessio Cela is supported by the EPSRC Horizon Europe Guarantee
grant EP/Y037162/1. Yi Qun Liu is supported by Summer Research Bursaries from Magdalene College and the Centre for Mathematical Sciences at the University of Cambridge.

\subsection*{AI disclosure}

AI was used solely to check for typographical errors and improve the wording. All mathematical content and ideas are the authors’ own, and the authors take full responsibility for the correctness of the paper.

\section{Stable curves}\label{sec:curves}
The nefness of the psi-classes on $\Mbar_{g,n}$ is well known; see
\cite[Proposition~4.7]{Keel99}. We give an alternative proof based on
an argument suggested by Rahul Pandharipande at the IH\'ES for smooth
families. We extend this argument to nodal families and to curves
contained in the boundary, using Koll\'ar's semipositivity results
\cite[Proposition~4.7]{Kollar90} in the form recalled below.

\begin{definition}[Semipositivity]\label{def:semipositivity}
A vector bundle $\cE$ on a scheme $X$ is \emph{semipositive}, or
\emph{nef}, if, for every morphism $f\colon B\to X$ from a smooth
projective connected curve and every quotient line bundle
$f^*\cE\twoheadrightarrow\mathcal Q$, one has
$\deg_B\mathcal Q\geq 0$.
\end{definition}

\begin{proposition}[{\cite[Proposition~6.7]{CLM21}}]
\label{prop:log-semipositivity}
Let $\pi\colon\cC\to B$ be a family of stable $n$-pointed curves over
a smooth projective curve, with smooth generic fibre. Let
$S_1,\ldots,S_n$ be the divisors defined by its marked sections and set
\[
    \cL=\omega_\pi(S_1+\cdots+S_n).
\]
For every integer $k\geq 2$, the vector bundle
\[
    \cE_k=\pi_*\cL^{\otimes k}
    =\pi_*\!\left(\omega_\pi^{\otimes k}
                  (kS_1+\cdots+kS_n)\right)
\]
is semipositive. In particular, $\deg_B\cE_k\geq 0$.
\end{proposition}

\begin{proof}[Proof of Theorem~\ref{thm:curves} (Following Pandharipande)]
We induct on $d=3g-3+n$. The case $d=0$ is immediate. Let
$f\colon B\to\Mbar_{g,n}$ be a morphism from a smooth projective
connected curve. 

Suppose first that $f(B)$ is contained in the boundary. Choose an
irreducible boundary divisor $D$ containing $f(B)$. A finite cover of
its normalisation is given by one of the clutching morphisms
\begin{align*}
    \xi_{\mathrm{irr}}\colon
    \Mbar_{g-1,n+2}\longrightarrow\Mbar_{g,n},
     \qquad \xi_{g_1,I}\colon
    \Mbar_{g_1,I\cup\{\ast\}}
    \times\Mbar_{g_2,J\cup\{\ast\}}
    \longrightarrow\Mbar_{g,n},
\end{align*}
where $g_1+g_2=g$ and $I\sqcup J=\{1,\ldots,n\}$.
The first morphism occurs only for $g\geq 1$.
In the second, both factors must satisfy the stability condition. Let
$\widetilde D$ denote the source of the corresponding clutching
morphism. Taking the normalisation of an irreducible component of
$B\times_D\widetilde D$ dominating $B$, we obtain a finite surjective
morphism $q\colon B'\to B$ such that $f\circ q$ factors through this
clutching morphism.

The cotangent line bundles satisfy
\[
    \xi_{\mathrm{irr}}^*\LL_i=\LL_i,
    \qquad
    \xi_{g_1,I}^*\LL_i=
    \begin{cases}
        \operatorname{pr}_1^*\LL_i,&i\in I,\\
        \operatorname{pr}_2^*\LL_i,&i\in J.
    \end{cases}
\]
The source of either clutching morphism has dimension $d-1$.
Consequently, the factor carrying the $i$-th marking has dimension
strictly smaller than $d$. By induction,
\[
    (\deg q)\deg_B f^*\LL_i
    =\deg_{B'}q^*f^*\LL_i\geq 0,
\]
which proves the required inequality in this case.

We may therefore assume that the corresponding family
$\pi\colon\cC\to B$ has smooth generic fibre. Write $S_j=s_j(B)$ and
set
\[
    \cL=\omega_\pi(S_1+\cdots+S_n).
\]
Since $\pi$ and $B$ are projective, the surface $\cC$ is projective.
Since the generic fibre of $\pi$ is smooth, $\cC$ is normal with
at worst rational double points \cite[p.~23]{CLM21}.
Moreover, $\pi$ is a local complete intersection morphism
\cite[Tags~0C59 and~069K]{stacks-project}. For
$k\geq 2$, we have $R^1\pi_*\cL^{\otimes k}=0$, and the vector bundle
$\cE_k=\pi_*\cL^{\otimes k}$ is semipositive by Proposition \ref{prop:log-semipositivity}. In particular,
$\deg_B\cE_k\geq 0$. We now apply Grothendieck--Riemann--Roch in the form of
\cite[Theorem~18.3]{Fulton98}. Let $T_\pi\in K^0(\cC)$ denote
the virtual relative tangent class of the local complete intersection morphism $\pi$. For any scheme $Z$ let 
\[
    \tau_Z\colon G_0(Z)\longrightarrow A_*(Z)_{\QQ}
\]
be the Riemann--Roch transformation of
\cite[Theorem~18.3]{Fulton98}, from the Grothendieck group of coherent sheaves on $Z$ to its Chow group with rational
coefficients. Since $R^1\pi_*\cL^{\otimes k}=0$ for $k\geq 2$, we have
$\pi_![\cL^{\otimes k}]=[\cE_k]$ in $G_0(B)$. Proper covariance \cite[Theorem 18.3.(1)]{Fulton98} therefore gives
\[
    \tau_B(\cE_k)=\pi_*\tau_{\cC}(\cL^{\otimes k}).
\]
By the module property \cite[Theorem 18.3.(2)]{Fulton98} ,
\[
\begin{aligned}
    \tau_B(\cE_k)
    &=\operatorname{ch}(\cE_k)\cap\tau_B(\OO_B),\\
    \tau_{\cC}(\cL^{\otimes k})
    &=\operatorname{ch}(\cL^{\otimes k})
      \cap\tau_{\cC}(\OO_{\cC}).
\end{aligned}
\]
Compatibility with lci pullback gives
\[
    \tau_{\cC}(\OO_{\cC})
    =\operatorname{td}(T_\pi)\cap\pi^*\tau_B(\OO_B).
\]
Since $B$ is smooth,
\[
    \tau_B(\OO_B)=\operatorname{td}(T_B)\cap[B].
\]
Moreover, $\pi$ is flat, so its lci pullback agrees with flat
pullback and $\pi^*[B]=[\cC]$. Combining these identities and
applying the projection formula, we obtain
\[
\begin{aligned}
    \operatorname{ch}(\cE_k)\operatorname{td}(T_B)\cap[B]
    &=
    \pi_*\!\left(
        \operatorname{ch}(\cL^{\otimes k})
        \operatorname{td}(T_\pi)
        \pi^*\operatorname{td}(T_B)\cap[\cC]
    \right)\\
    &=
    \operatorname{td}(T_B)\cap
    \pi_*\!\left(
        \operatorname{ch}(\cL^{\otimes k})
        \operatorname{td}(T_\pi)\cap[\cC]
    \right).
\end{aligned}
\]
The class $\operatorname{td}(T_B)$ is invertible in
$A^*(B)_{\QQ}$, so cancellation yields
\[
    \operatorname{ch}(\cE_k)\cap[B]
    =
    \pi_*\!\left(
        \operatorname{ch}(\cL^{\otimes k})
        \operatorname{td}(T_\pi)\cap[\cC]
    \right)
    \quad\text{in }A_*(B)_{\QQ}.
\]

Put $\ell=c_1(\cL)$ and
$t_j=\operatorname{td}_j(T_\pi)\in A^j(\cC)_{\QQ}$,
where $A^*(\cC)_{\QQ}$ denotes the operational Chow ring.
Only components of codimension at most two contribute after
capping with $[\cC]$. Since
$\operatorname{ch}(\cL^{\otimes k})=\exp(k\ell)$, the
codimension-two component of
$\operatorname{ch}(\cL^{\otimes k})\operatorname{td}(T_\pi)$ is
\[
    \frac{k^2}{2}\ell^2+k\ell t_1+t_2.
\]
Taking the zero-dimensional component on $B$, we therefore obtain
\[
    c_1(\cE_k)\cap[B]
    =
    \pi_*\!\left(
        \left(\frac{k^2}{2}\ell^2+k\ell t_1+t_2\right)
        \cap[\cC]
    \right).
\]
Taking degrees gives
\[
    \deg_B\cE_k
    =
    \frac{k^2}{2}\cL^2
    +k\deg\!\left(\ell t_1\cap[\cC]\right)
    +\deg\!\left(t_2\cap[\cC]\right)
    =
    \frac{k^2}{2}\cL^2+O(k),
\]
since $t_1$ and $t_2$ are independent of $k$.
It follows that $\cL^2\geq 0$. On the other hand, adjunction and the
disjointness of the sections give $\cL|_{S_i}\cong\OO_{S_i}$.

Let $b\colon\widetilde{\cC}\to\cC$ be a resolution of singularities,
and let $\widetilde S_i$ be the strict transform of $S_i$. Since $S_i$
lies in the smooth locus,
\[
    (b^*\cL)^2=\cL^2\geq 0,
    \qquad b^*\cL\cdot\widetilde S_i=0,
    \qquad \widetilde S_i^2=S_i^2.
\]
If $S_i^2>0$, the Hodge index theorem implies that $b^*\cL$ is
numerically trivial. This contradicts
\[
    b^*\cL\cdot\widetilde F
    =\cL\cdot F
    =2g-2+n>0,
\]
where $F$ is a general fibre of $\pi$ and $\widetilde F$ is its strict
transform. Hence $S_i^2\leq 0$, and relative adjunction yields
\[
    \deg_B f^*\LL_i
    =\deg_B s_i^*\omega_\pi
    =-S_i^2\geq 0.
\]
\end{proof}

\section{Genus-zero stable maps to flag varieties}\label{sec:flags}
% To be written.

Let
\[
    X=\prod_{\alpha=1}^{s}
    \operatorname{Fl}(d_{\alpha,1},\ldots,d_{\alpha,k_\alpha};V_\alpha),
\]
where $V_\alpha$ is a complex vector space and
\[
    0<d_{\alpha,1}<\cdots<d_{\alpha,k_\alpha}<\dim V_\alpha.
\]
The $\alpha$-th factor parametrises flags
\[
    U_{\alpha,1}\subset\cdots\subset U_{\alpha,k_\alpha}
    \subset V_\alpha,
    \qquad \dim U_{\alpha,r}=d_{\alpha,r}.
\]
The Picard number of $X$ is $\rho=\sum_{\alpha=1}^{s}k_\alpha$.
For each pair $(\alpha,r)$, there is a projection
\[
    \phi_{\alpha,r}\colon X
    \longrightarrow \operatorname{Gr}(d_{\alpha,r},V_\alpha),
    \qquad
    (U_{b,\bullet})_{b=1}^{s}\longmapsto U_{\alpha,r},
\]
obtained by retaining only the $r$-th subspace of the $\alpha$-th
flag. Enumerate these $\rho$ projections as
$\phi_j\colon X\to G_j$, where $G_j$ denotes the corresponding
Grassmannian.
Enumerate these projections as $\phi_j\colon X\to G_j$ for $ 1\leq j\leq\rho,$
and set $H_j=\phi_j^*\OO_{G_j}(1),$
where $\OO_{G_j}(1)$ is the Pl\"ucker line bundle. The classes of
$H_1,\ldots,H_\rho$ form a basis of $\Pic(X)$ and generate its
simplicial nef cone. Let $\zeta_1,\ldots,\zeta_\rho$ be the dual
Schubert curve classes, so that $H_j\cdot\zeta_k=\delta_{jk}.$ Write an effective curve class as
\[
    \beta=\sum_{j=1}^{\rho}e_j\zeta_j,
    \qquad e_j=H_j\cdot\beta\geq 0,
    \qquad e=\sum_{j=1}^{\rho}e_j,
\]
and put $J=\{j:e_j>0\}$. Throughout this section, assume that
$n\geq 1$ and $n+e\geq 4$.

On $\Mbar_{0,n}(X,\beta)$, denote the cotangent line
bundle at the $r$-th marking by $\LL_r$, and write
\[
    \psi_r=c_1(\LL_r),
    \qquad L_r^j=\ev_r^*H_j,
    \qquad 1\leq r\leq n,\quad 1\leq j\leq\rho,
\]
where $\ev_r\colon \Mbar_{0,n}(X,\beta) \to X$ is the evaluation morphism.

\begin{lemma}
\label{lem:flags-zero-degrees}
To prove Theorem~\ref{thm:flags}, it suffices to treat the case
$e_j>0$ for every $1\leq j\leq\rho$.
\end{lemma}

\begin{proof}
If $\beta=0$, then \( \Mbar_{0,n}(X,0)=X\times\overline M_{0,n}.\) The cotangent line bundles are pulled back from the second factor, and the evaluation line bundles from the first.
The assertion therefore follows from Theorem~\ref{thm:curves}.

Suppose now that $J=\{j:e_j>0\}$ is nonempty. Forgetting the
steps of the flags indexed by $j\notin J$ gives a projection
\[
    q\colon X\longrightarrow Y,
\]
where $Y$ is a product of partial flag varieties with Picard number $|J|$. For $j\in J$, denote the corresponding Pl\"ucker line bundle on $Y$ by $H_j^Y$, so that $q^*H_j^Y=H_j$.

Let $f\colon C\to X$ be a stable map of class $\beta$. For $j\notin J$, the line bundle $f^*H_j$ has degree zero
on every irreducible component of $C$. Since the $H_j$ detect every nonzero effective curve class, composition with
$q$ contracts no additional components. It therefore induces a morphism
\[
    F\colon\Mbar_{0,n}(X,\beta)
    \longrightarrow\Mbar_{0,n}(Y,q_*\beta)
\]
which preserves the pointed domain. Consequently,
\[
    \LL_i=F^*\LL_i^Y,
    \qquad
    L_i^j=F^*(L_i^j)^Y\quad(j\in J).
\]
The hyperplane-marking construction is compatible with $F$, so we also have $v_X=F^*\circ v_Y$. All multidegrees of $q_*\beta$ are strictly positive. Applying the theorem to $Y$ and pulling
back therefore gives the result.
\end{proof}

We will assume for the rest of the paper that $e_j>0$ for all $j=1,\ldots,\rho$.

\subsection{Divisors on $\Mbar_{0,n}(X,\beta)$}\label{sec:divisors}

We briefly recall the divisor classes used in \cite[Section~5]{CS}.

\begin{itemize}
    \item \emph{Tangency divisors.}
    For $e_j\geq 2$, let
    \[
    T_{G_j,e_j}\in\Pic_{\QQ}\bigl(\Mbar_{0,n}(G_j,e_j)\bigr)
    \]
    be the class of the locus of stable maps $f\colon C\to G_j$ for which the inverse image of a fixed general hyperplane section is not a reduced set of $e_j$ points in the smooth locus of $C$.
    
    Composition with $\phi_j\colon X\to G_j$ followed by stabilisation induces
    \[
        \Phi_j\colon\Mbar_{0,n}(X,\beta)\longrightarrow\Mbar_{0,n}(G_j,e_j).
    \]
    Let $T_j\in\Pic_{\QQ}(\Mbar_{0,n}(X,\beta))$ be the pullback under
    $\Phi_j$ of $T_{G_j,e_j}$.

    \item \emph{Incidence divisors.}
    For a rational class $\gamma\in\operatorname{Nef}^2(X)$, set
    \[
        H_\gamma=(\pi_{n+1})_*\ev_{n+1}^*\gamma
        \in\Pic_{\QQ}(\Mbar_{0,n+1}(X,\beta)),
    \]
    where
    \[
        \pi_{n+1}\colon\Mbar_{0,n+1}(X,\beta)
        \longrightarrow\Mbar_{0,n}(X,\beta)
    \]
    is the universal curve. The codimension-two Schubert
    classes (see \S\ref{sec: curves}) form a basis of $A^2(X)_{\QQ}$. Their nonnegative real span is the cone $\operatorname{Nef}^2(X)$ of numerical codimension-two classes having nonnegative intersection with every effective surface.

    \item \emph{Classes from the moduli space of pointed curves.}
    For $n+e\geq 4$ and $\beta\ne 0$, these are the classes in
    the image of the homomorphism $v$ in \eqref{eqn: map-v}.
\end{itemize}

\begin{theorem}[{\cite[Theorem~5.1 and its proof]{CS}}]
\label{thm:flags-picard}
Assume that $e_j>0$ for every $1\leq j\leq\rho$, that $n\geq 1$,
and that $n+e\geq 4$. Let $\gamma_1,\ldots,\gamma_s$ be the
codimension-two Schubert classes on $X$, and choose a $\QQ$-basis \footnote{
The proof of \cite[Theorem~5.1]{CS} relies on Oprea's description
of the rational Picard group \cite[Theorem~1]{Oprea05}.
The characteristic-zero assumption enters through Oprea's use
of mixed Hodge theory in the proof of \cite[Section~2.2, Lemma~1]{Oprea05}.
}
$A_1,\ldots,A_t$ of
\[
    \Pic_{\QQ}\!\left(
        \overline M_{0,n+e}/
        (\mathfrak S_{e_1}\times\cdots\times\mathfrak S_{e_\rho})
    \right).
\]
Then
\[
    \{v(A_a)\}_{a=1}^{t}
    \;\cup\;
    \{H_{\gamma_h}\}_{h=1}^{s}
    \;\cup\;
    \{T_j:e_j\geq 2\}
    \;\cup\;
    \{\ell_r^j:1\leq r\leq n,\ 1\leq j\leq\rho\}
\]
is a $\QQ$-basis of
$\Pic_{\QQ}\bigl(\Mbar_{0,n}(X,\beta)\bigr)$.

Moreover, after extending $v$ to real coefficients, the nef cone
admits the direct sum decomposition
\[
\operatorname{Nef}\bigl(\Mbar_{0,n}(X,\beta)\bigr)
=
v\!\left(\operatorname{Nef}\!\left(
\overline M_{0,n+e}/(\mathfrak S_{e_1}\times\cdots\times\mathfrak S_{e_\rho})
\right)\right)
\oplus\bigoplus_{h=1}^{s}\mathbb R_{\geq 0}H_{\gamma_h}
\oplus\bigoplus_{\substack{1\leq j\leq\rho\\ e_j\geq 2}}\mathbb R_{\geq 0}T_j
\oplus\bigoplus_{\substack{1\leq r\leq n\\1\leq j\leq\rho}}\mathbb R_{\geq 0}\ell_r^j.
\]
\end{theorem}

\subsection{Schubert curves and surfaces}\label{sec: curves}

We first give the geometric constructions used in the test families.

\begin{lemma}
\label{lem:flags-curves-through-point}
For every $x\in X$ and every $1\leq j\leq\rho$, there is a
translate $R_j\subset X$ of a Schubert curve such that
\[
    x\in R_j,\qquad R_j\cong\mathbb P^1,\qquad
    H_k\cdot R_j=\delta_{kj}.
\]
In particular, $[R_j]=\zeta_j$.
\end{lemma}
\begin{proof}
Extend the partial flag represented by $x$ in each factor to a
complete flag:
\[
    0=F_0\subset F_1\subset\cdots\subset F_{\dim V}=V.
\]
Suppose that the $j$-th vector space in $x$ corresponds to the step of dimension $d$ in the completed flag.
Keeping all other steps and factors fixed, and varying only the $d$-dimensional subspace $U_d$ subject to
\[
    F_{d-1}\subset U_d\subset F_{d+1}.
\]
yields
\[
    R_j\cong\mathbb P(F_{d+1}/F_{d-1})\cong\mathbb P^1.
\]
The choice $U_d=F_d$ gives the point $x$. The projection $\phi_j$ maps $R_j$ to a line in the Pl\"ucker embedding and every other projection $\phi_k$ is constant. 
\end{proof}

\begin{lemma}
\label{lem:flags-schubert-surfaces}
Let $\gamma_1,\ldots,\gamma_s$ be the Schubert basis of
$A^2(X)_{\QQ}$, consisting of the classes of the
codimension-two Schubert varieties. There are Schubert
surfaces $S_1,\ldots,S_s$ such that
\[
    \gamma_\ell\cdot[S_h]=\delta_{h\ell}.
\]
Each $S_h$ is isomorphic to $\mathbb P^2$,
$\mathbb P^1\times\mathbb P^1$, or $\mathbb F_1$, and admits
a pencil with no fixed components, a simple base point $x_h$,
and a smooth rational general member of class $\eta_h$ such that
\[
    0\leq H_j\cdot\eta_h\leq 1\quad\text{for every }j,
    \qquad \sum_{j=1}^{\rho}H_j\cdot\eta_h\leq 2.
\]
Here simplicity means that two general members meet
transversely at $x_h$.
\end{lemma}

Before proceeding with the proof, we recall the Schubert notation. For a partial flag variety
\[
    Y=\operatorname{Fl}(d_1,\ldots,d_m;V),
    \qquad 0=d_0<d_1<\cdots<d_m<d_{m+1}=N=\dim V,
\]
choose a basis $v_1,\ldots,v_N$ of $V$ and write
$E_k=\langle v_1,\ldots,v_k\rangle$. Let $G=\operatorname{GL}(V)$.
The subgroup
\[
    P=\{g\in G:g(E_{d_a})=E_{d_a}
                    \text{ for }1\leq a\leq m\}
\]
is the stabiliser of the chosen partial flag, and the map
\[
    gP\longmapsto
    (gE_{d_1}\subset\cdots\subset gE_{d_m})
\]
identifies $G/P$ with $Y$.

Let $B\subset P$ be the stabiliser of the complete flag
$E_\bullet$. Thus $B$ is the subgroup of invertible upper
triangular matrices in the chosen basis. Let $B^-$ be the
subgroup of invertible lower triangular matrices.

The Schubert varieties are indexed by the set
\[
    W^P=
    \bigl\{w\in\mathfrak S_N:
       w(d_{a-1}+1)<\cdots<w(d_a)
       \text{ for }1\leq a\leq m+1\bigr\}.
\]
Write $\ell(w)$ for the number
of inversions of $w$, and represent $w$ in $G$ by its
permutation matrix. The ordinary and opposite Schubert
varieties are, respectively,
\[
    Y_w=\overline{BwP/P},
    \qquad
    Y^w=\overline{B^-wP/P}.
\]
They satisfy
\[
    \dim Y_w=\ell(w),
    \qquad
    \operatorname{codim}_Y Y^w=\ell(w).
\]
For a product $X$ of partial flag varieties, take products
of these varieties in the individual factors. We denote the
resulting varieties by $X_w$ and $X^w$, where $w$ is a tuple
of permutations and $\ell(w)$ is the sum of their lengths.
\begin{proof}
Use the Schubert notation introduced above. After reindexing, write
$\gamma_h=[X^{w_h}]$, where $\ell(w_h)=2$, and set $S_h=X_{w_h}$.
These are surfaces, and Schubert duality gives
\[
    \gamma_\ell\cdot[S_h]
    =[X^{w_\ell}]\cdot[X_{w_h}]
    =\delta_{h\ell};
\]
see \cite[Proposition~1.3.6(i) and the following paragraph]{Brion}.
We now describe these surfaces and construct the required pencils.

First consider a single factor
\[
    Y=\operatorname{Fl}(d_1,\ldots,d_m;V),
    \qquad 0=d_0<d_1<\cdots<d_m<d_{m+1}=\dim V.
\]
Retain the complete flag $E_\bullet$ and the groups $B\subset P$
introduced above. Denote the Pl\"ucker line bundles on $Y$ by
$h_1,\ldots,h_m$ and their dual curve classes by
$\xi_1,\ldots,\xi_m$, and put $I=\{d_1,\ldots,d_m\}$.

A Schubert surface $Y_w$ is indexed by an element $w\in W^P$
of length two. Such an element has the form $w=s_p s_q$, where
$p\ne q$ and $s_a=(a,a+1)$. If $|p-q|>1$, the condition
$w\in W^P$ is equivalent to $p,q\in I$. If $|p-q|=1$, it is
equivalent to $q\in I$. This gives the following three cases.

\begin{itemize}
\item \emph{Two nonadjacent steps.}
Suppose that $p=d_a$ and $q=d_b$, with $q-p>1$.
The surface $Y_{s_p s_q}$ is obtained by fixing all other
flag steps and varying
\[
    E_{p-1}\subset U_p\subset E_{p+1},
    \qquad
    E_{q-1}\subset U_q\subset E_{q+1}.
\]
These choices are independent and  \( Y_{s_p s_q}\cong
    \mathbb P(E_{p+1}/E_{p-1})
    \times\mathbb P(E_{q+1}/E_{q-1})
    \cong\mathbb P^1\times\mathbb P^1.
\) A curve of bidegree
$(1,1)$ has class $\xi_a+\xi_b$ in $Y$. Note that we use a pencil of $(1,1)$-curves because its members share a base point. 

\item \emph{Two adjacent retained steps.}
Suppose that $p=d_a$ and $p+1=d_{a+1}$. Set
\[
    W=E_{p+2}/E_{p-1},
    \qquad
    \ell_0=E_p/E_{p-1},
    \qquad
    \Pi_0=E_{p+1}/E_{p-1}.
\]
Thus $W$ has dimension three, $\ell_0$ is a line, and $\Pi_0$
is a plane. Keeping all other flag steps fixed, the varying
subspaces $U_p\subset U_{p+1}$ determine a flag
$\ell\subset\Pi$ in $W$. The two Schubert surfaces are
\[
\begin{aligned}
    Y_{s_p s_{p+1}}
    &\cong
    \{(\ell,\Pi)\in\operatorname{Fl}(1,2;W):
        \ell\subset\Pi_0\},\\
    Y_{s_{p+1}s_p}
    &\cong
    \{(\ell,\Pi)\in\operatorname{Fl}(1,2;W):
        \ell_0\subset\Pi\}.
\end{aligned}
\]

On the first surface, projection to $\Pi$ gives \(Y_{s_p s_{p+1}}
    \cong\operatorname{Bl}_{[\Pi_0]}\mathbb P(W^\vee).
\) Dually, \(Y_{s_{p+1}s_p}
    \cong\operatorname{Bl}_{[\ell_0]}\mathbb P(W).
\)
Both surfaces are therefore isomorphic to $\mathbb F_1$.

On the first surface, let $E$ be the exceptional curve and
$F$ a fibre of the ruling given by projection to
$\ell\in\mathbb P(\Pi_0)$. The two Pl\"ucker bundles restrict as
\[
    h_a|_{Y_{s_p s_{p+1}}}\cong\OO(F),
    \qquad
    h_{a+1}|_{Y_{s_p s_{p+1}}}\cong\OO(E+F),
\]
and all other $h_c$ restrict trivially. It follows that $[E]=\xi_a$ and $[F]=\xi_{a+1}$ as curve classes in $Y$. On the second surface, the roles of $a$ and $a+1$ are interchanged. In either case, a member of $|E+F|$ has class $\xi_a+\xi_{a+1}$. We take a pencil of lines through a point different from the blow-down centre in $|E+F|$ (and with a unique simple base point $x_h\notin E$).

\item \emph{Only one of two adjacent steps retained.}
Suppose first that $p=d_a$ and $p+1\notin I$. The surface
$Y_{s_{p+1}s_p}$ is obtained by fixing all other steps and
varying
\(
    E_{p-1}\subset U_p\subset E_{p+2}.
\)
Hence
\( Y_{s_{p+1}s_p}
    \cong\mathbb P(E_{p+2}/E_{p-1})
    \cong\mathbb P^2.
\)
If instead $p+1=d_a$ and $p\notin I$, the surface
$Y_{s_p s_{p+1}}$ is obtained by varying
\(
    E_{p-1}\subset U_{p+1}\subset E_{p+2},
\)
with all other steps fixed. Thus
\(Y_{s_p s_{p+1}}
    \cong\operatorname{Gr}(2,E_{p+2}/E_{p-1})
    \cong\mathbb P^2.
\)
In both cases, $h_a$ restricts to $\OO_{\mathbb P^2}(1)$,
and every other $h_c$ restricts trivially. Lines on the
surface therefore have class $\xi_a$ in $Y$.
We take the pencil of lines through a fixed point $x_h$.
This is its unique simple base point, at which we attach
the fixed residual stable map.
\end{itemize}

For a product $X$, a Schubert surface is either a Schubert surface in one factor, with all other factors fixed, or a product of Schubert curves in two distinct factors. The latter is again $\mathbb P^1\times\mathbb P^1$, and its
$(1,1)$-curves have class $\zeta_j+\zeta_k$ for distinct
$j,k$. This proves the
asserted classification of the surfaces $S_h$.
\end{proof}

\subsection{Test curves and their intersection numbers}

Assume that $e_j>0$ for every $j$, that $n\geq 1$, and that
$n+e\geq 4$. We use the four types of test curves used in \cite{CIHS} for projective spaces. See also the proof of \cite[Theorem~5.1]{CS}. By Lemma~\ref{lem:flags-schubert-surfaces},
choose Schubert surfaces $S_1,\ldots,S_s$ with
$\gamma_\ell\cdot[S_h]=\delta_{h\ell}$ and the pencils constructed
in its proof. Throughout, $A$ denotes
an arbitrary class in
\[
    \Pic_{\QQ}\!\left(
        \overline M_{0,n+e}/
        (\mathfrak S_{e_1}\times\cdots\times\mathfrak S_{e_\rho})
    \right).
\]

\subsubsection*{Varying contracted curves}

Let $b\colon B\to\overline M_{0,n+e}$ be a morphism from a
smooth projective curve, and let $\pi\colon\cC_B\to B$ be
the corresponding family of stable pointed curves.
Denote its original marking sections by $p_1,\ldots,p_n$
and its auxiliary marking sections by
\[
    q_{j,a}\colon B\longrightarrow\cC_B,
    \qquad
    1\leq j\leq\rho,\quad 1\leq a\leq e_j.
\] 
Denote the composition of $b$
with the quotient map by $\bar b$.
Fix $x\in X$ and choose the curves $R_j$ of class $\zeta_j$
through $x$ as in Lemma~\ref{lem:flags-curves-through-point}. Contract the varying pointed
curve to $x$ and attach at each $q_{j,a}$ a copy of $R_j$, mapped
isomorphically to $R_j$. Keep the original $n$ markings on the
contracted curve, and denote the resulting family by $\alpha_B$.
Curves in the quotient can be treated after a finite base change
labelling the auxiliary markings.

\begin{lemma}\label{lem:flags-alpha}
For the family $\alpha_B$ constructed above, we have
\begin{equation}\label{eq:flags-alpha-intersections}
\begin{aligned}
    \alpha_B\cdot v(A)&=\deg_B\bar b^*A, &
    \alpha_B\cdot H_{\gamma_h}&=0,\\
    \alpha_B\cdot T_k&=0, &
    \alpha_B\cdot \ell_r^k&=0,\\
    \alpha_B\cdot\psi_i&=\deg_B\bar b^*\psi_i.
\end{aligned}
\end{equation}
Here the formula involving $T_k$ applies whenever $e_k\geq 2$.
\end{lemma}

\begin{proof}
Choose the hyperplane sections used in the construction of $v$
so that their pullbacks $D_k$ to $X$ avoid $x$. Each attached
copy of $R_j$ meets $D_j$ transversely in one point and is
disjoint from $D_k$ for $k\ne j$. Marking these intersections
therefore adds exactly one auxiliary marking to each tail.
After forgetting the map, each tail has only two special
points, its auxiliary marking and its attaching node, and
is contracted. The auxiliary marking is transferred to
the original section $q_{j,a}$ on the contracted core.
Thus the resulting family of stable pointed curves is
precisely the family classified by $b$. Consequently,
\(
    \alpha_B\cdot v(A)=\deg_B\bar b^*A.
\)

All original markings lie on the core, which is mapped
constantly to $x$. Every evaluation map is therefore
constant along $\alpha_B$, giving
\(
    \alpha_B\cdot \ell_r^k=0.
\)

The total family maps into the fixed union $\bigcup_jR_j\subset X$. This is one-dimensional, thus
\(
    \alpha_B\cdot H_{\gamma_h}=0.
\)

Moreover, the inverse image of $D_k$ on every fibre consists of $e_k$ distinct smooth points, one on each tail of class $\zeta_k$. The family avoids the corresponding tangency
divisor, so $\alpha_B\cdot T_k=0$.

Finally, attaching the tails does not change the family near any of the original marking sections. The cotangent line at the $i$-th marking is therefore the same as in the
family classified by $b$.
\end{proof}

\subsubsection{Moving markings}

Fix $r$ and $j$, and choose a Schubert curve $R_j$ of class
$\zeta_j$. Attach $R_j$ at a fixed point to a fixed stable map
of class $\beta-\zeta_j$ carrying all original markings except
$p_r$. Vary $p_r$ along $R_j$, keeping the map and all other markings fixed. Denote the resulting family, parametrised by $R_j\cong\mathbb P^1$, by $B_{rj}$.

\begin{lemma}\label{lem:flags-moving-marking}
For the family $B_{rj}$ constructed above, we have
\begin{equation}\label{eq:flags-marking-intersections}
\begin{aligned}
    B_{rj}\cdot v(A)&=0, &
    B_{rj}\cdot H_{\gamma_h}&=0,\\
    B_{rj}\cdot T_k&=0, &
    B_{rj}\cdot \ell_l^k&=\delta_{rl}\delta_{jk},\\
    B_{rj}\cdot\psi_i&=-\delta_{ri}.
\end{aligned}
\end{equation}
The formula involving $T_k$ applies whenever $e_k\geq 2$.
\end{lemma}

\begin{proof}
Let $a\in R_j$ be the attaching point. Only the evaluation
map at $p_r$ varies, and it identifies the parameter curve
with $R_j$. Hence
\[
    B_{rj}\cdot \ell_l^k
    =\delta_{rl}(H_k\cdot R_j)
    =\delta_{rl}\delta_{jk}.
\]

As in the proof of Lemma \ref{lem:flags-alpha}, one sees that 
 \(
    B_{rj}\cdot H_{\gamma_h}=0.
\)
and
\(
    B_{rj}\cdot T_k=0.
\)

To compute the intersection with $v(A)$, choose the divisors
$D_k$ so that they avoid the image of $a$ and their pullbacks
to the fixed residual curve are reduced, pairwise disjoint
and supported away from the nodes and markings. Marking the
inverse images adds exactly one point to $R_j$, namely
$q=R_j\cap D_j$. For $p_r\notin\{a,q\}$, the component $R_j$
has three special points, namely $a$, $p_r$ and $q$.
After forgetting the map, this component gives the unique
three-pointed rational curve. The remaining pointed curve
is fixed. When $p_r$ collides with $a$ or $q$, inserting the required
contracted component and stabilising gives the same three-pointed tail attached to the same fixed curve.
Thus 
\(
    B_{rj}\cdot v(A)=0.
\)

Finally, before stable completion, the universal family is
\[
    R_j\times R_j\longrightarrow R_j,
\]
with projection to the second factor. The moving marking is the diagonal $\Delta$, and the attaching section is
$\{a\}\times R_j$. These sections meet at $(a,a)$. Blowing up this point gives the stable completion. The strict transform $\widetilde\Delta$ is the marking section and satisfies
\begin{equation}\label{eqn: self-int-diag-tilde}
    \widetilde{\Delta}^2=\Delta^2-1=2-1=1.
\end{equation}
Thus
\(
    B_{rj}\cdot\psi_r=-\widetilde\Delta^2=-1.
\)
Every other marking lies on the fixed residual curve,
and the family is constant near its section. Hence
$B_{rj}\cdot\psi_i=0$ for $i\ne r$.
\end{proof}

\subsubsection*{Moving nodes}

For $e_j\geq 2$, fix a stable map
\[
    f_0\colon(C_0,p_1,\ldots,p_n,a)\longrightarrow X
\]
of class $\beta-2\zeta_j$, where $a$ is an additional marking
used for attachment. Put $x=f_0(a)$, and choose a translate
$R_j\subset X$ of a Schubert curve of class $\zeta_j$ through $x$.
Take two copies $R_j^{(1)}$ and $R_j^{(2)}$, each identified
with $R_j$. For $t\in R_j\setminus\{x\}$, form the nodal curve
\[
    C_t
    =
    C_0
    \underset{a\sim x^{(1)}}{\cup}
    R_j^{(1)}
    \underset{t^{(1)}\sim t^{(2)}}{\cup}
    R_j^{(2)},
\]
where $x^{(1)}$ and $t^{(\nu)}$ denote the points corresponding
to $x$ and $t$ on the respective copies of $R_j$.
Map $C_0$ by $f_0$ and both copies of $R_j$ isomorphically onto $R_j\subset X$. 

As $t$ approaches $x$, the two attaching points on
$R_j^{(1)}$ collide. The stable limit inserts a contracted
$\mathbb P^1$, mapped to $x$, to which $C_0$, $R_j^{(1)}$,
and $R_j^{(2)}$ are attached at three distinct points.
Denote the resulting complete family, parametrised by
$R_j\cong\mathbb P^1$, by $C_j$.

\begin{lemma}\label{lem:flags-moving-node}
For the family $C_j$ constructed above, with $e_j\geq 2$, we have
\begin{equation}\label{eq:flags-node-intersections}
\begin{aligned}
    C_j\cdot v(A)&=0, &
    C_j\cdot H_{\gamma_h}&=0,\\
    C_j\cdot T_k&=2\delta_{jk}, &
    C_j\cdot \ell_r^k&=0,\\
    C_j\cdot\psi_i&=0.
\end{aligned}
\end{equation}
The formula involving $T_k$ applies whenever $e_k\geq 2$.
\end{lemma}

\begin{proof}
Clearly
\( C_j\cdot \ell_r^k=0\) and \(\ C_j\cdot\psi_i=0\). Also, the total family therefore has one-dimensional image in $X$, and thus $C_j\cdot H_{\gamma_h}=0$.

For $k\ne j$, composition with $\phi_k$ contracts both copies
of $R_j$. After stabilisation, the resulting family of maps
is constant, so $C_j\cdot T_k=0$. Under $\phi_j$ followed by
the Pl\"ucker embedding, the two copies of $R_j$ map
isomorphically to the same line. The calculation of
\cite[Proposition~2.5(i)]{CIHS} therefore gives
\[
    C_j\cdot T_j=2.
\]

The divisors $D_k\in|H_k|$ avoid $a$ for the right choice of $a$ and the
images of all nodes and markings of the fixed residual map.
Each copy of $R_j$ acquires one auxiliary marking at
$q=R_j\cap D_j$, with $q\ne a$, and none from the other
divisors.

For $t\ne a,q$, the outer copy of $R_j$ has only two special
points: its attaching node and its auxiliary marking.
After forgetting the map, it contracts and transfers its
marking to the point $t$ on the inner copy. The inner copy
then has three special points, namely $a$, $q$, and $t$,
and therefore gives a constant three-pointed rational tail. When $t=a$, stable completion inserts a contracted component
joining $C_0$ and the two copies of $R_j$. After forgetting the map, both copies contract and transfer
their auxiliary markings to this component, again giving
the same three-pointed tail. When $t=q$, we have a contracted four-pointed component
between the two copies of $R_j$, carrying both auxiliary
markings. The unmarked outer copy $R_j^{(2)}$ of $R_j$
contracts after forgetting the map and stabilising. The same is true for the inner copy $R_j^{(1)}$ of $R_j$,
which has only two nodes. The remaining component stabilises
to a three-pointed tail. If the newly added four-pointed
component is reducible, forgetting the attachment to the
outer copy makes one of its components unstable. Contracting
this component again leaves the same three-pointed rational tail. This implies that
\[
    C_j\cdot v(A)=0.
\]
\end{proof}

\subsubsection*{Pencils on Schubert surfaces}

For each $h$, choose on $S_h$ a pencil of rational curves
as constructed in Lemma~\ref{lem:flags-schubert-surfaces},
with a simple base point $x_h$ and member class $\eta_h$
satisfying
\[
    0\leq H_j\cdot\eta_h\leq 1\quad\text{for all }j,
    \qquad \sum_{j=1}^{\rho}H_j\cdot\eta_h\leq 2.
\]
Let $b_h\colon\widetilde S_h\to S_h$ be the blow-up of
all the base points of the pencil, and let
\(
    \pi_h\colon\widetilde S_h\longrightarrow\mathbb P^1
\)
be the resulting family of rational curves. Since $x_h$
is a simple base point, the exceptional divisor
$E_h=b_h^{-1}(x_h)$ is a section of $\pi_h$ with
$E_h^2=-1$.

Along this section, attach a fixed stable map of class
$\beta-\eta_h$ carrying all $n$ markings, whose attaching
point maps to $x_h$. Denote the resulting family of stable
maps, parametrised by $\mathbb P^1$, by $D_h$.

\begin{lemma}\label{lem:flags-surface-pencil}
For the family $D_h$ constructed above, we have
\begin{equation}\label{eq:flags-surface-intersections}
\begin{aligned}
    D_h\cdot v(A)&=0, &
    D_h\cdot H_{\gamma_l}&=\delta_{hl},\\
    D_h\cdot T_k&=0, &
    D_h\cdot \ell_r^k&=0,\\
    D_h\cdot\psi_i&=0.
\end{aligned}
\end{equation}
The formula involving $T_k$ applies whenever $e_k\geq 2$.
\end{lemma}

\begin{proof}
Essentially by definition, one has
\[
    D_h\cdot H_{\gamma_l}
    =\gamma_l\cdot[S_h]
    =\delta_{hl}.
\]

All original markings lie on the fixed residual curve,
and the family is constant near their sections. Hence
\[
    D_h\cdot \ell_r^k=0,
    \qquad
    D_h\cdot\psi_i=0.
\]

For each $k$, choose a general hyperplane in the Pl\"ucker
embedding of $G_k$ avoiding $\phi_k(x_h)$ and the following
finitely many points: the images of the nodes and of the singularities of the pencil members, and the images of the irreducible components that are mapped constantly to $G_k$.
Choose these hyperplanes so that their pullbacks to the
fixed curve of class $\beta-\eta_h$ are reduced, pairwise disjoint, and disjoint from the original markings. If $H_k\cdot\eta_h=0$, the moving subcurve maps constantly
under $\phi_k$ to $\phi_k(x_h)$, which lies outside the
chosen hyperplane. If $H_k\cdot\eta_h=1$, its unique
component of positive degree maps isomorphically to a
Pl\"ucker line containing $\phi_k(x_h)$. This line cannot
be contained in the chosen hyperplane, and its inverse
image is one reduced smooth point of the domain. Thus every member of the family avoids the corresponding tangency divisor, and
\[
    D_h\cdot T_k=0.
\]

Finally, mark the inverse images of these hyperplanes
and put
\[
    m_h=\sum_{k=1}^{\rho}H_k\cdot\eta_h\in\{1,2\}.
\]
The auxiliary markings on the residual curve are fixed.
The moving subcurve carries $m_h$ auxiliary markings,
together with its fixed attaching point.

If $m_h=1$, forgetting the map and stabilising contracts
the moving subcurve and transfers its auxiliary marking
to the fixed attaching point on the residual curve.
If $m_h=2$, the moving subcurve stabilises to the unique
three-pointed rational tail, attached to the same fixed
residual curve.

These descriptions also hold for reducible pencil members
and when the two auxiliary markings collide. At such a
collision, stable completion inserts a component carrying
both markings; after forgetting the map, the remaining
moving components contract, leaving the same three-pointed
tail. The hyperplane-marking construction therefore extends along $D_h$ and is constant, giving
\(
    D_h\cdot v(A)=0.
\)
\end{proof}

\section{Expressing psi-classes in terms of our basis}
\label{sec:flags-proof}

\begin{proof}[Proof of Theorem~\ref{thm:flags}]
When $\beta=0$, the sum is empty and $v$ is pullback from
$\overline M_{0,n}$ under the projection $\Mbar_{0,n}(X,0)=X\times\overline M_{0,n}\to\overline M_{0,n}$. Assume $\beta \neq 0$. By Lemma~\ref{lem:flags-zero-degrees}, we may assume that
$e_j>0$ for every $j$. By Theorem~\ref{thm:flags-picard},
there are unique rational coefficients $a_h$, $b_j$ and $c_{rj}$,
and a unique class
\[
    A\in\Pic_{\QQ}\!\left(
        \overline M_{0,n+e}/
        (\mathfrak S_{e_1}\times\cdots\times\mathfrak S_{e_\rho})
    \right),
\]
such that
\begin{equation}\label{eq:flags-psi-decomposition}
    \psi_i
    =v(A)+\sum_{h=1}^{s}a_hH_{\gamma_h}
    +\sum_{\substack{1\leq j\leq\rho\\ e_j\geq 2}}b_jT_j
    +\sum_{r=1}^{n}\sum_{j=1}^{\rho}c_{rj}\,\ell_r^j.
\end{equation}
We determine these coefficients using the four types of test
curves constructed above.

Let $b\colon B\to\overline M_{0,n+e}$ be a morphism from a
smooth projective curve, and let $\bar b$ be its composition
with the quotient map. Intersecting
\eqref{eq:flags-psi-decomposition} with $\alpha_B$ and applying
Lemma~\ref{lem:flags-alpha}, we obtain
\[
    \deg_B\bar b^*A
    =\alpha_B\cdot\psi_i
    =\deg_B\bar b^*\psi_i.
\]
Thus the pullback of $A-\psi_i$ to $\overline M_{0,n+e}$ is
numerically trivial. Numerical equivalence and linear equivalence coincide for
rational divisor classes on $\overline M_{0,n+e}$ by
\cite[Section~2, Theorem~1]{Keel92}, and pullback under
the finite quotient map is injective on rational Picard groups. Consequently, $A=\psi_i$.

Next, for every $1\leq r\leq n$ and $1\leq j\leq\rho$,
Lemma~\ref{lem:flags-moving-marking} gives
\[
    c_{rj}=B_{rj}\cdot\psi_i=-\delta_{ri},
\]

For every $j$ with $e_j\geq 2$,
Lemma~\ref{lem:flags-moving-node} similarly gives
\[
    2b_j=C_j\cdot\psi_i=0,
\]
so all tangency coefficients vanish. Finally,
Lemma~\ref{lem:flags-surface-pencil} gives
\[
    a_h=D_h\cdot\psi_i=0
    \qquad(1\leq h\leq s),
\]
so all incidence coefficients vanish as well. Substituting
these coefficients into \eqref{eq:flags-psi-decomposition}
yields
\[
    \psi_i=v(\psi_i)-\sum_{j=1}^{\rho}c_1(L_i^j).
\]

\end{proof}

\section{Small degrees and the nefness criterion}\label{sec:small-cases}

\begin{proof}[Proof of Theorem~\ref{thm:flags}(iii)]
Suppose $\beta\ne 0$ and $n+e\leq 3$. In this setting, some of the divisors and test curves introduced in \S\ref{sec:divisors} and \S\ref{sec: curves} require different definitions. We circumvent this difficulty by employing the following trick. But we employ the following trick. By
Lemma~\ref{lem:flags-zero-degrees} we may assume that all $e_j$
are positive. Put $N=4-e$ and let
\[
 u\colon\Mbar_{0,N}(X,\beta)\longrightarrow\Mbar_{0,n}(X,\beta)
\]
forget the last $N-n$ markings. A section of $u$ is obtained by
attaching at $p_i$ a fixed contracted tail carrying the $i$-th
marking and the extra markings. Thus $u^*$ is injective.
The evaluation classes at the retained markings pull back to
the corresponding classes upstairs. The same holds for incidence
and tangency classes, since they come from the space of unmarked maps.

Since $N+e=4$, we can determine $u^*\psi_i$ using
Theorem~\ref{thm:flags-picard} and the four test families of
\S\ref{sec:flags}. 

\begin{itemize}
\item \emph{Varying contracted curves.}
Apply Lemma~\ref{lem:flags-alpha} with $N$ in place of $n$.
Since $N+e=4$, we may take $B=\overline M_{0,4}$ and
\(
    b\colon B\xrightarrow{\mathrm{id}}\overline M_{0,N+e}.
\)
Let
\(
    \alpha_B\colon B\longrightarrow\Mbar_{0,N}(X,\beta)
\)
be the resulting family of stable maps. It is easy to see that the
composition
\[
    B\xrightarrow{\alpha_B}\Mbar_{0,N}(X,\beta)
    \xrightarrow{u}\Mbar_{0,n}(X,\beta)
\]
is constant.

Consequently
\[
    \alpha_B\cdot u^*\psi_i=0.
\]
Let $v(A)$ be the component of $u^*\psi_i$ in the image of
$v$ with respect to the decomposition of
Theorem~\ref{thm:flags-picard}, and let
\[
    q\colon\overline M_{0,4}\longrightarrow
    \overline M_{0,4}/
    (\mathfrak S_{e_1}\times\cdots\times\mathfrak S_{e_\rho})
\]
be the quotient morphism.
By Lemma~\ref{lem:flags-alpha}, we obtain
\[
    0=\alpha_B\cdot u^*\psi_i
     =\alpha_B\cdot v(A)
     =\deg_B q^*A.
\]
Since $B\cong\mathbb P^1$, it follows that $q^*A=0$.
As pullback under the finite quotient morphism $q$ is
injective on rational Picard groups, we conclude that $A=0$.

\item \emph{Moving markings.}
The morphism $u$ contracts $B_{rj}$ for $r>n$. Suppose $r\leq n$.
If $e=2$, then $n=r=i=1$ and $N=2$. The fixed component
of class $\beta-\zeta_j$ remains
stable after forgetting the marking $p_2$. Hence, by the same
computation as in Lemma~\ref{lem:flags-moving-marking}, we have
\(
    B_{1j}\cdot u^*\psi_1=-1.
\)

If $e=1$, then $\beta=\zeta_j$ and $N=3$. The fixed
component is mapped constantly to $X$ and carries the two
markings different from $p_r$, together with the attaching
point $a$.

Suppose first that $n=2$. After forgetting the marking $p_3$,
the fixed component becomes unstable and is contracted.
The remaining marking on this component is transferred to
the attaching point $a$ on $R_j$. Thus we obtain a family
of maps in which one marking moves along $R_j$ and the other
is fixed at $a$.

Before stable completion, the family is given by the projection
\[
    R_j\times R_j\longrightarrow R_j
\]
onto the second factor. The moving marking is given by the
diagonal $\Delta$, and the fixed marking by the constant
section $\Sigma=\{a\}\times R_j$. These sections meet at
$(a,a)$. Blowing up this point gives the stable completion,
and the strict transforms of the two sections satisfy
\[
    \widetilde\Delta^2=\Delta^2-1=2-1=1,
    \qquad
    \widetilde\Sigma^2=\Sigma^2-1=0-1=-1.
\]
We therefore obtain
\[
    B_{rj}\cdot u^*\psi_i=
    \begin{cases}
        -1 & \text{if } r=i,\\
         1 & \text{if } r=3-i,\\
         0 & \text{if } r=3.
    \end{cases}
\]

Suppose now that $n=1$. Then $i=r=1$. After forgetting
the markings $p_2$ and $p_3$, the fixed component is
contracted and only the moving marking $p_1$ remains.
The resulting family is $R_j\times R_j\to R_j$, with
marking section given by the diagonal $\Delta$. Since
there is no longer a fixed marking with which $p_1$ can
collide, no blow-up is required. Hence
\[
    B_{1j}\cdot u^*\psi_1=-\Delta^2=-2.
\].

\item \emph{Moving nodes.}
The family $C_j$ occurs only when $\beta=2\zeta_j$, $n=1$
and $N=2$. After forgetting $p_2$, the contracted component
becomes unstable and $p_1$ is transferred to the fixed
attaching point $x$ on $R_j^{(1)}$. When the moving node
meets $x$, stable completion requires blowing up the
intersection of the constant marking section $\Sigma$
with the diagonal. Thus, by relative adjunction,
\[
    C_j\cdot u^*\psi_1
    =-\widetilde\Sigma^2=-(\Sigma^2-1)=1.
\]
Since $C_j\cdot T_j=2$ by
Lemma~\ref{lem:flags-moving-node}, the coefficient of $T_j$
in $u^*\psi_1$ is $1/2$.

\item \emph{Pencils on Schubert surfaces.}
The fixed part of the family $D_h$ has class $\beta-\eta_h$
and carries all $N$ markings. After forgetting the extra
markings, it becomes unstable precisely when $\eta_h=\beta$
and $n=1$. By Lemma~\ref{lem:flags-schubert-surfaces},
this can occur only if $\beta=\zeta_j$ or
$\beta=\zeta_j+\zeta_k$ with $j\ne k$.

In this case, $p_1$ is transferred to the exceptional divisor
$E_h$ of the blow-up of $S_h$ at $x_h$. Since $x_h$ is a
simple base point of the pencil, $E_h$ is a section of
the resulting family. As $E_h^2=-1$, relative adjunction
gives
\[
    D_h\cdot u^*\psi_1=-E_h^2=1.
\]
In all other cases, the marking remains on the fixed part
of the family, so $D_h\cdot u^*\psi_i=0$ as in Lemma \ref{lem:flags-surface-pencil}.
\end{itemize}
These intersections give the pullbacks of the four expressions
in Theorem~\ref{thm:flags}(iii). Injectivity of $u^*$ proves
the identities.
\end{proof}

\begin{proof}[Proof of Corollary~\ref{cor:flags-nef}]
We work with the original target $X$, allowing some or all of the
$e_j$ to vanish. Suppose first that $n+e\geq 3$.
By Theorem~\ref{thm:flags}, the class
\[
    \psi_i+\sum_{j\in J}\ell_i^j
\]
is nef. For constant maps this follows from Theorem~\ref{thm:curves}.
For $n+e\geq 4$ it follows from the nefness of $v(\psi_i)$. For $n+e=3$ and $\beta\ne0$, the class is $\ell_{3-i}^j$, $\tfrac12 T_j$ or $H_{h_jh_k}$. The first is nef. For the other two, their
pullbacks under $u$ are nef by Theorem~\ref{thm:flags-picard},
so the classes themselves are nef by restriction to a section
of $u$. Since each $L_i^j$ is nef, the inequalities in part~(i)
are sufficient.

To prove necessity, first let $e_j>0$. Move $p_i$ along a line
of class $\zeta_j$ attached to a fixed map of class
$\beta-\zeta_j$ carrying the other markings, as in
Lemma~\ref{lem:flags-moving-marking}. If $(n,e)=(2,1)$, put the
other marking at a fixed point of the same line instead.
Denote the resulting test curve by $B$. In both cases,
the moving section is the strict transform of the diagonal
after blowing up a single point. Hence
\(
    B\cdot\psi_i=-1,
\) and \(
    B\cdot\ell_i^r=\delta_{jr}.
\)
It follows that
\(
    B\cdot\left(\psi_i+\sum_{r=1}^{\rho}a_r\ell_i^r\right)
    =a_j-1.
\)
Thus nefness implies $a_j\geq 1$.

Suppose now that $e_j=0$. Let $B\subset X$ be a
Schubert line of class $\zeta_j$, constructed as in
Lemma~\ref{lem:flags-curves-through-point} by fixing
complete flags in each factor of $X$ and varying only
the subspace corresponding to the $j$-th step. Fix a smooth $(n+e)$-pointed rational curve $C$, with
original markings $p_1,\ldots,p_n$ and auxiliary markings
$q_{k,a}$ for $k\in J$ and $1\leq a\leq e_k$. For each $x\in B$, map $C$ constantly to $x$ and attach
at each $q_{k,a}$ a Schubert line $R_k(x)$ of class
$\zeta_k$ through $x$, mapped isomorphically onto its image. The resulting family is trivial near the original marking
sections, while the evaluation map at $p_i$ is the inclusion
$B\hookrightarrow X$. Consequently,
\(
    B\cdot\psi_i=0,
\) and \(
    B\cdot\ell_i^r=\delta_{jr}.
\)
It follows that
\(
    B\cdot\left(\psi_i+\sum_{r=1}^{\rho}a_r\ell_i^r\right)
    =a_j.
\)
Thus nefness implies $a_j\geq 0$.
The same construction applies when $\beta=0$, in which
case there are no attached lines.

Finally, suppose that $n=e=1$ and $\beta=\zeta_j$.
Write $X=Y\times Z$, where
\[
    Y=\operatorname{Fl}(d_1,\ldots,d_m;V)
\]
is the factor of $X$ from which the projection
$\phi_j\colon X\to\operatorname{Gr}(d,V)$ arises, with
$d=d_a$ for some $1\leq a\leq m$.

A stable map of class $\zeta_j$ with one marking is a line
together with a point on it. The line is obtained by varying
$U_d$ between fixed subspaces $U_{d-1}\subset U_{d+1}$
and keeping all other flag steps and the point of $Z$ fixed.
The two subspaces are recovered as the intersection and the
span of the $d$-planes on the line. Thus
\[
    \Mbar_{0,1}(X,\zeta_j)\cong\widetilde Y\times Z,
\]
where
\(
    \widetilde Y=\operatorname{Fl}(d'_1,\ldots,d'_{m'};V),
\)
and $d'_1<\cdots<d'_{m'}$ are the elements of the set
\(
    \bigl(\{d_1,\ldots,d_m\}\cup\{d-1,d+1\}\bigr)
    \setminus\{0,\dim V\}.
\)

Write $\mathcal U_s$ for the universal subbundle of rank $s$
on $\widetilde Y$ and put $P_s=\det(\mathcal U_s^\vee)$,
with $P_0$ and $P_{\dim V}$ trivial. The tangent line at
the marked point is
\[
    \operatorname{Hom}(\mathcal U_d/\mathcal U_{d-1},
    \mathcal U_{d+1}/\mathcal U_d).
\]
Dualising gives
\[
    \LL_1\cong
    (\mathcal U_d/\mathcal U_{d-1})\otimes
    (\mathcal U_{d+1}/\mathcal U_d)^\vee
    \cong P_{d-1}\otimes P_{d+1}\otimes P_d^{-2}.
\]
Since $P_d=L_1^j$, the coefficient of $c_1(P_d)$ in
\[
    \psi_1+\sum_{r=1}^{\rho}a_r\ell_1^r
\]
is $a_j-2$. If $\phi_r$ arises from the factor $Y$ and
parametrises subspaces of dimension $d-1$ or $d+1$, then
the coefficient of $\ell_1^r$ is $a_r+1$. Every newly
inserted step contributes a Pl\"ucker class with coefficient
$1$, while all remaining evaluation classes have coefficient
$a_r$.

\end{proof}

\bibliographystyle{alpha}
\bibliography{bib}

\end{document}